\documentclass[12pt]{article}
\usepackage[utf8]{inputenc}
\usepackage{lmodern}
\usepackage{xcolor}
\usepackage{soul}
\usepackage[a4paper,scale=0.8]{geometry}
\usepackage{amsmath,amssymb,amsthm}

\usepackage[colorlinks=true,linkcolor=blue,citecolor=blue,urlcolor=blue]{hyperref}
\usepackage{xcolor}

\newtheorem{theorem}{Theorem}[section]
\newtheorem{conjecture}{Conjecture}[section]
\newtheorem{observation}{Observation}
\newtheorem{lemma}{Lemma}[section]
\newtheorem{claim}[lemma]{Claim}

\newcounter{yitingcomment}

\title{A rainbow version of Ore's theorem}
\author{
  Luyi Li\thanks{Research Center for Applied Mathematics, Renmin University of China, Beijing 100086, China.
     Email: \texttt{liluyi@ruc.edu.cn}}
  \and
  Ping Li\thanks{School of Mathematics and Statistics, Shaanxi Normal University, Xi'an, Shaanxi 710062, China.
     Email: \texttt{lp-math@snnu.edu.cn}}
\and
Yiting Wang\thanks{{Institute of Science and Technology Austria, Klosterneuburg, Austria. Email: {\tt yiting.wang@ista.ac.at}}}
\and
Lan Wei \thanks{Mathematical Research Center, Shandong University, Jinan 250100, China. Email: {\tt lanwei@mail.sdu.edu.cn}}
}

\date{}

\begin{document}
\maketitle

\begin{abstract}

Let $\mathcal{G}=\{G_1,\ldots,G_n\}$ be a graph system on a common vertex set $V$ of size $n\geq 3$. A Hamiltonian cycle $C$ on $V$ is rainbow in $\mathcal{G}$ if there exists a bijection $\phi:E(C)\to[n]$ such that $e\in E(G_{\phi(e)})$ for every $e\in E(C)$. Ore's theorem states that an $n$-vertex graph $G$ is Hamiltonian if $d_G(x)+d_G(y)\geq n$ for every pair of nonadjacent vertices $x,y\in V(G)$. We prove that if each $G_i$ satisfies Ore's condition, then $\mathcal{G}$ contains a rainbow Hamiltonian cycle. This answers a question asked independently by Bradshaw and by Li et al. The degree-sum bound is best possible for every $n\geq 3$.

\smallskip

\noindent\textbf{Keywords:} graph system, Dirac's Theorem, Ore-type condition, rainbow Hamiltonian cycle

\noindent\textbf{2020 Mathematics Subject Classification.} 05C38, 05C15.
\end{abstract}

\section{Introduction}

Many results in graph theory give sufficient conditions for a graph to contain a Hamiltonian cycle. A classical one is Dirac's theorem~\cite{Dirac1952}, which states that every graph $G$ of order $n\geq 3$ with minimum degree at least $n/2$ contains a Hamiltonian cycle. In 1960, Ore~\cite{Ore1960} showed that the minimum degree condition can be replaced by a condition on the degree sums of nonadjacent vertices. Let
$$\sigma_2(G)=\min\{d_G(x)+d_G(y):xy\notin E(G), x\ne y\},$$
where we set \(\sigma_2(G)=+\infty\) if \(G\) is complete. Ore's theorem says that every graph \(G\) of order \(n\geq 3\) with \(\sigma_2(G)\geq n\) contains a Hamiltonian cycle. Many other sufficient conditions for Hamiltonicity have been found since (see, e.g., \cite{BondyChvatal1976,ChvatalErdos1972,Fan1984,Meyniel1973}).

Rainbow analogues of classical results in extremal graph theory have been studied extensively in recent years. Write $[m]=\{1,\ldots,m\}$.
A \emph{graph system} $\mathcal G=\{G_i: i\in[m]\}$ consists
of $m$ not necessarily distinct graphs with a common vertex set $V$ (we think of the edges of $G_i$ as having color $i$).
If $e=xy\in E(G_i)$, then we say that the edge $e$ {\em admits} color $i$ or the color $i$ is {\em available} for $e$.
A graph $H$ on a subset of $V$ is \emph{partially colored}
if a subset of its edges is assigned distinct available colors,
and is \emph{rainbow} in $\mathcal G$ if such an assignment
exists for all its edges.
If all the graphs in $\mathcal G$ are identical and $m\geq |E(H)|$, then finding a rainbow copy of $H$ is the same as finding a copy of $H$ in a single graph.
See \cite{SWW-survey} for a survey of rainbow structures in graph systems.

Do the classical degree conditions for Hamiltonicity still suffice in the rainbow setting? For Dirac's theorem, Joos and Kim~\cite{JoosKim2020} proved that every graph system \(\mathcal G=\{G_i: i\in [n]\}\) on \(n\geq 3\) vertices with \(\delta(G_i)\geq n/2\) for each \(i\in[n]\) contains a rainbow Hamiltonian cycle. Thus, the minimum degree threshold for Hamiltonicity remains unchanged in the rainbow setting.

Bradshaw~\cite{Bradshaw2021} and, independently, Li, Li and Li~\cite{LiLiLi2023} asked whether Ore's degree-sum condition also suffices in the rainbow setting.
\begin{conjecture}\label{conj}
    Let $\mathcal G=\{G_i:i\in[n]\}$ be a graph system on $n\geq 3$
vertices. If $\sigma_2(G_i)\geq n$ for each $i\in[n]$, then $\mathcal G$ contains a rainbow Hamiltonian cycle.
\end{conjecture}
Liu, Chen and Ma~\cite{liu2025hamiltonian} proved that $\mathcal{G}$ contains a rainbow Hamiltonian cycle under the stronger assumption that $d_{G_p}(x)+d_{G_q}(y)\geq n$ for all $p,q\in[n]$ whenever $xy\notin E(G_i)$ for some $i\in[n]$. Li, Wang and Yan~\cite{2026LiOre} obtained results on rainbow pancyclicity and vertex-pancyclicity under the same assumption.
Recently, Li and Luo~\cite{LiLuo2025} proved that every graph system satisfying the hypotheses of Conjecture~\ref{conj} either contains a rainbow Hamiltonian cycle or is rainbow
Hamiltonian-connected.

We prove Conjecture~\ref{conj}, thereby establishing a rainbow analogue of Ore's theorem. 
\begin{theorem}\label{thm}
    Let $\mathcal G=\{G_i:i\in[n]\}$ be a graph system on $n\geq 3$
vertices. If $\sigma_2(G_i)\geq n$ for each $i\in[n]$, then $\mathcal G$ contains a rainbow Hamiltonian cycle.
\end{theorem}

Recently, Zhang and You~\cite{ZhangYou2026} also obtained this result as a corollary of their work on rainbow Hamiltonian
paths under Ore's condition. In this paper, we give a short and direct proof using a different approach.

The degree sum condition is best possible. To see this, let \(G\) be the graph obtained by adding a new vertex adjacent to exactly one vertex of \(K_{n-1}\), and let \(\mathcal G\) consist of \(n\) identical copies of \(G\). Then \(\sigma_2(G)=n-1\), but \(\mathcal G\) contains no rainbow Hamiltonian cycle.

\subsection*{Outline of the proof}
Suppose that $\mathcal G$ contains no rainbow Hamiltonian cycle.
An averaging argument gives an edge $st$ admitting more than $n/2$
colors. By the result of Li and Luo, there is a rainbow Hamiltonian
path from $s$ to $t$. Every color admitted by $st$ must already occur
on the path, since otherwise we could close it to a rainbow Hamiltonian cycle. 

We extend this observation to a set $P$ of uncolored edges on a
Hamiltonian cycle. We reserve a set $A$ of $|P|-1$ colors with which
we can color $P\setminus\{e\}$ for any $e\in P$. All edges outside
$P$ receive distinct available colors outside $A$. Any color outside
$A$ admitted by an edge of $P$ can complete the coloring. As before,
every such \emph{completing color} must already occur on the Hamiltonian cycle.

Among all such choices with more than $n/2$ completing colors, we
maximize $|P|$. Keeping $P$ and $A$ fixed, we now allow the Hamiltonian cycle and
its coloring to vary. The key step is to show that leaving one extra
edge uncolored allows at most one completing color to be missing.
The proof uses Ore's condition and the maximality of $|P|$ in a
switching argument.

Finally, orient a Hamiltonian cycle with just $P$ uncolored and let $c$ be the
unused color outside $A$. More than $n/2$ vertices have outgoing edges
carrying completing colors. These vertices form an independent set in
$G_c$, since otherwise a switch using $c$ would leave one extra edge
uncolored and two completing colors missing. This contradicts Ore's
condition.

\section{Proof of Theorem~\ref{thm}}
We prove Theorem~\ref{thm} by contradiction.
Suppose that $\mathcal G$ satisfies the hypotheses of Theorem~\ref{thm}
but contains no rainbow Hamiltonian cycle. Write $d_i(x)=d_{G_i}(x)$
and $D_i(xy)=d_i(x)+d_i(y)$. By assumption, $D_i(xy)\ge n$ whenever
$xy\notin E(G_i)$.

Throughout this section, a \emph{cycle} means a Hamiltonian cycle of the
complete graph on $V$. We allow cycles to be partially colored.
Colored edges receive distinct available colors. An uncolored edge need
not belong to any $G_i$.

\paragraph{Flexible pairs.}
Let $\emptyset\ne P\subseteq\binom V2$ and $A\subseteq[n]$. We call
the pair $(P,A)$ \emph{flexible} if
\begin{equation}\label{eq:omit}
  \text{for every }e\in P,\text{ the edges of } P\setminus\{e\}
  \text{ can be colored bijectively with }A.
\end{equation}
The \emph{completing colors} of $(P,A)$ form the set
\[
  B(P,A)=\{i\in[n]\setminus A:P\cap E(G_i)\ne\emptyset\}.
\]
By \eqref{eq:omit}, for every $i\in B(P,A)$, the edges of $P$ can be
colored bijectively with $A\cup\{i\}$.

Let $Q$ be a cycle containing $P$ and using no color in $A$. We call
$Q$ a \emph{full realization} of $(P,A)$ if its uncolored edges are
exactly $P$, and a \emph{partial realization} with \emph{gap} $e$ if
they are exactly $P\cup\{e\}$ for some $e\notin P$.

In either realization, a color outside $A$ is \emph{unused} if it does
not occur on $Q$. Since $|A|=|P|-1$, a full realization has one unused
color and a partial realization has two. 

\begin{observation}\label{obs:completing}
Every full realization of a flexible pair $(P,A)$ uses every color in $B(P,A)$.
\end{observation}

\begin{proof}
Otherwise, for some unused color $i\in B(P,A)$, we can color
$P$ bijectively with $A\cup\{i\}$, obtaining a rainbow cycle, a contradiction.
\end{proof}

\paragraph{Switches.}
Fix an orientation of a cycle $Q$. Let $xy$ and $uv$ be distinct edges
of $Q$, where $y$ and $v$ are the successors of $x$ and $u$, respectively.
A \emph{switch} at $xy$ with $uv$ deletes $xy$ and $uv$ and adds $xu$ and $yv$.
The edges $xu$ and $yv$ join the two paths of $Q-\{xy,uv\}$ into a
cycle $Q'=Q-\{xy,uv\}+\{xu,yv\}$.
Both added edges are left uncolored, even when $\{xu,yv\}=\{xy,uv\}$.
All other edges retain their colors.

The following lemma shows that every partial realization can be turned into a full realization using at most one switch.

\begin{lemma}\label{lem:gap}
Let $Q$ be a partial realization of a flexible pair $(P,A)$ with gap $e$
and unused colors $a,b$. Then $Q$ can be turned into a full realization
of $(P,A)$.
Moreover, if $D_a(e)+D_b(e)\geq 2n$, we can switch $e$ with an edge
$e'$ of color $h\notin B(P,A)$ so that one new edge admits both $a$
and $b$, and the other admits at least one of them.
\end{lemma}

\begin{proof}
If $D_a(e)+D_b(e)<2n$, then $e$ admits at least one of $a,b$ by Ore's
condition. Assigning such a color to $e$ gives a full realization.

Now suppose that $D_a(e)+D_b(e)\geq 2n$.
We show that a full realization can be obtained by a switch
satisfying the stated properties.
Orient $Q$ and write $e=xy$. 
For each $i\in\{a,b\}$, we have
\[
\sum_{uv\in E(Q)\setminus\{xy\}}
|\{xu,yv\}\cap E(G_i)|
=d_i(x)+d_i(y)=D_i(e),
\]
since $u$ and $v$ range over $V\setminus\{x\}$ and
$V\setminus\{y\}$, respectively, each exactly once.
As $D_a(e)+D_b(e)\geq 2n$, there exists an edge
$e'=uv$ such that $|\{xu,yv\}\cap E(G_a)|+|\{xu,yv\}\cap E(G_b)|\geq 3$.


Switch $e$ with $e'$. One of the new edges $xu,yv$ admits both
colors and the other admits at least one. We can therefore assign
$a$ and $b$ to the two new edges in some order.

If $e'\in P$, the remaining uncolored edges are precisely
$P\setminus\{e'\}$. By \eqref{eq:omit}, we can color them bijectively
with $A$ and get a rainbow cycle, a contradiction. Hence $e'\notin P$.
Since $e$ was the gap, $e'$ had some color $h$ on $Q$. 
We now have a full realization with $h$ unused and Observation~\ref{obs:completing} implies that $h\notin B(P,A)$.
\end{proof}

We are now ready to prove Theorem~\ref{thm}.
\begin{proof}[{Proof of Theorem~\ref{thm}}]



We begin by finding a flexible pair with a large number of completing colors:
\begin{claim}\label{claim:initial}
There exists a flexible pair $(P,A)$ admitting a full
realization and satisfying $|B(P,A)|>n/2$.
\end{claim}

\begin{proof}[Proof of Claim~\ref{claim:initial}]

Indeed, the desired flexible pair $(P,A)$ can always be chosen with $|P|=1$ and $A=\emptyset$. We first show that there is an edge admitting more than $n/2$ colors.
Let $\overline{G_i}$ denote the complement of $G_i$.
Summing Ore's condition over the nonedges of $G_i$ gives
\[
n|E(\overline{G_i})|
\leq \sum_{xy\in E(\overline{G_i})}D_i(xy)
=\sum_{v\in V}d_i(v)(n-1-d_i(v))
\leq \frac{n(n-1)^2}{4}.
\]
Each $d_i(v)$ is counted once per nonneighbor, and the
factors sum to $n-1$. Thus,
$|E(\overline{G_i})|\leq (n-1)^2/4<\binom{n}{2}/2$,
so the average number of colors per pair exceeds $n/2$.

Fix an edge $st$ admitting more than $n/2$ colors.
Since $\mathcal G$ has no rainbow Hamiltonian cycle,
Li and Luo~\cite[Corollary~1.6]{LiLuo2025} guarantee a rainbow
Hamiltonian path from $s$ to $t$.
Adding $st$ uncolored gives a full realization of $(\{st\},\emptyset)$.
Since $(\{st\},\emptyset)$ is flexible and
$|B(\{st\},\emptyset)|>n/2$, it is the desired pair.
\end{proof}
Among all flexible pairs satisfying the conclusion of Claim~\ref{claim:initial}, choose $(P,A)$ maximizing $|P|$
and write $B=B(P,A)$.

\begin{claim}\label{claim:maximality}
Let $Q$ be a partial realization of $(P,A)$ and suppose that $a\in B$
is unused. Every colored edge of $Q$ belonging to $G_a$ has its color in $B$.
\end{claim}
\begin{proof}[{Proof of Claim~\ref{claim:maximality}}]

Suppose that some edge $p\in E(Q)\cap E(G_a)$ has color $h\notin B$.
Set $P'=P\cup\{p\}$ and $A'=A\cup\{a\}$. We show that $(P',A')$
satisfies the conclusion of Claim~\ref{claim:initial}, contradicting
the maximality of $|P|$.


Let $r\in P'$. If $r\in P$, then by the flexibility of $(P,A)$, we can color $P\setminus\{r\}$ bijectively with $A$ and assign $a$ to $p$. If $r=p$, then $P'\setminus\{r\}=P$ can be colored bijectively with $A'$ since $a\in B$. Thus $(P',A')$ is flexible.

Since $p$ admits $h$ and $h\notin A'$, we have $
  B(P',A')\supseteq (B\setminus\{a\})\cup\{h\}
$,
so $|B(P',A')|\geq |B|>n/2$.
Because $a$ was unused, removing the color of $p$ gives a partial
realization of $(P',A')$ with the same gap. Lemma~\ref{lem:gap} then
gives a full realization, contradicting maximality.
\end{proof}

We now use Claim~\ref{claim:maximality} to prove an analogue of Observation~\ref{obs:completing} for partial realizations.

\begin{claim}\label{claim:partial-colors}
Every partial realization of $(P,A)$ uses at least $|B|-1$ colors from $B$.
\end{claim}
\begin{proof}[{Proof of Claim~\ref{claim:partial-colors}}]

We first show that if a partial realization has unused colors $a\in B$
and $h\notin B$, then its gap $e$ satisfies $D_a(e)<n$.
Indeed, $e$ cannot admit $h$, since coloring it with $h$ would leave
$a$ unused in a full realization, contrary to Observation~\ref{obs:completing}.
Thus $D_h(e)\geq n$. If $D_a(e)\geq n$ as well, Lemma~\ref{lem:gap}
gives a switch at $e$ producing an edge that admits both $a$ and $h$.
Coloring this edge with $h$ and leaving the other as the gap contradicts
Claim~\ref{claim:maximality}, since $a$ remains unused.

Now suppose that a partial realization leaves two colors $a,b\in B$
unused. By Observation~\ref{obs:completing}, its gap $e$ admits neither
color, so $D_a(e),D_b(e)\geq n$. By Lemma~\ref{lem:gap}, we can switch
$e$ with an edge $e'$ of color $h\notin B$ so that both new edges $f,g$
admit a common color from $\{a,b\}$, say $b$. By
Claim~\ref{claim:maximality} applied before the switch, $e'$ does not
admit $a$, so $D_a(e')\geq n$. Since the switch preserves the multiset
of endpoints,
\[
  D_a(f)+D_a(g)=D_a(e)+D_a(e')\geq 2n.
\]
Yet we may color either $f$ or $g$ with $b$ and leave the other as the
gap. Both partial realizations have unused colors $a\in B$ and $h\notin B$.
Applying the bound just proved to each gives $D_a(f)<n$ and $D_a(g)<n$,
a contradiction.
\end{proof}

Finally, orient a full realization of $(P,A)$ with unused color $c$.
Let $X$ consist of the vertices whose outgoing edge has a color in $B$.
By Observation~\ref{obs:completing}, $|X|=|B|>n/2$.

We claim that $X$ is independent in $G_c$. Suppose that $xu\in E(G_c[X])$.
Switch the outgoing edges $xy,uv$ of $x,u$ and color $xu$ with $c$.
Since both deleted edges had colors in $B$ and $c\notin B$, the resulting
partial realization with gap $yv$ uses only $|B|-2$ colors from $B$,
contrary to Claim~\ref{claim:partial-colors}.

Consequently, for any distinct $x,u\in X$, we have $
  d_c(x)+d_c(u)\leq 2(n-|X|)<n$, 
which contradicts Ore's condition.
\end{proof}

\section{Concluding remarks}


For a graph $G$ on $n$ vertices, let $v_1,v_2,\ldots,v_n$ be an ordering of its vertices such that $d_1\le d_2\le\cdots\le d_n$, where $d_i=d_G(v_i)$ for each $i\in[n]$. We call $(d_1,d_2,\ldots,d_n)$ the degree sequence of $G$.
P\'osa \cite{Posa1962} and Chv\'atal \cite{Chvatal1972} gave sufficient conditions for Hamiltonicity in terms of the degree sequence. We conjecture the following rainbow version of Chv\'atal's theorem.

\begin{conjecture}\label{conj:Chvatal}
Let $\mathcal{G}=\{G_1,\ldots,G_n\}$ be a graph system on a common vertex set of size $n\ge 3$. For each $i\in[n]$, let $d_1^{(i)}\le d_2^{(i)}\le\cdots\le d_n^{(i)}$ be the degree sequence of $G_i$. Suppose that for every $i\in[n]$ and every integer $1\le j<n/2$,
\[
d_j^{(i)}\ge j+1 \text{ or } d_{n-j}^{(i)}\ge n-j.
\]
Then $\mathcal{G}$ contains a rainbow Hamiltonian cycle.
\end{conjecture}

Since every graph satisfying Ore's condition also satisfies Chv\'atal's degree sequence condition, Conjecture~\ref{conj:Chvatal} would generalize Theorem \ref{thm}. As a first step, one could try to prove a rainbow version of P\'osa's theorem, where $d_j\ge j+1$ for every integer $1\le j<n/2$.

One can also look for rainbow analogues of results on panconnectivity, pancyclicity and vertex-pancyclicity (see~\cite{SWW-survey}).
We believe that the proof of Theorem~\ref{thm} can be adapted to give an Ore-type theorem for rainbow pancyclicity, but we do not pursue this here. 
It is worth mentioning that Ma, Guo, Liu and Hong~\cite{MaGuoLiuHong2026} proved the rainbow pancyclicity recently.

\section*{Acknowledgments}
The authors initially worked on this problem in two independent groups and later collaborated to refine the proof. The third and fourth authors are particularly grateful to Prof.~Guanghui Wang for bringing this problem to their attention and for valuable discussions during the early stages of this work. The third author also thanks Prof.~Wang for his warm hospitality during a research visit to Shandong University.

This work was supported by the National Natural Science Foundation of
China under Grant Nos.~12501501 and 12201375 and the European Research Council (ERC), via grant agreements ``RANDSTRUCT'' No.~101076777.

\section*{Disclosure}
The present version contains a simplified the proof compared with the first version of this paper.
The authors used ChatGPT to assist in discussing proof strategies, checking and developing the proof of Theorem~\ref{thm}. 
The authors take full responsibility for the mathematical arguments, results, and conclusions, all of which were carefully reviewed and verified by them.

\end{document}